\documentclass[12pt,reqno]{amsart}
\usepackage[a4paper,margin=30mm]{geometry}
\usepackage{amsmath,amssymb,amsthm}
\usepackage{color,pict2e}
\usepackage[unicode,hidelinks,bookmarksnumbered]{hyperref}
\newtheorem{theorem}{Theorem}[section]
\newtheorem{proposition}[theorem]{Proposition}
\newtheorem{lemma}[theorem]{Lemma}
\newtheorem{corollary}[theorem]{Corollary}
\theoremstyle{definition}
\newtheorem{example}[theorem]{Example}
\theoremstyle{remark}

\DeclareMathOperator{\conv}{conv}
\DeclareMathOperator{\inter}{int}
\DeclareMathOperator{\relint}{relint}
\DeclareMathOperator{\pos}{pos}
\hypersetup{pdftitle={Five antipodal points and the illumination of a three-dimensional convex body},
  pdfauthor={Senlin Wu},
  pdfsubject={Antipodality and homothetic covering in three dimensions}}
\title[Five antipodal points and illumination]{Five antipodal points and the illumination of a three-dimensional convex body}
\author{Senlin Wu}
\date{}
\begin{document}
\begin{abstract}
Let $K$ be a three-dimensional convex body containing five points
that are pairwise antipodal with respect to $K$. We prove that
$K$ is a parallelepiped or that seven directions suffice to illuminate
its boundary. The convex hull of seven vertices of a cube attains
this bound. We also exhibit two polytopes with illumination numbers
five and six, respectively, for which the same set of five points
is a maximum antipodal set.
\end{abstract}
\maketitle

\section{Introduction}
Levi~\cite{Levi54} studied coverings of bounded plane convex sets by
homothetic copies with a prescribed ratio. In 1955 he showed that
three translates of the interior of a plane convex body suffice to
cover it unless it is a parallelogram, which requires four~\cite{Levi}.
In 1957 Hadwiger~\cite{Had57} asked for the least $N_d$ such that each
convex body in $\mathbb R^d$ lies in the interior of the union of
$N_d$ of its translates. Gohberg and Markus~\cite{GM} conjectured that every convex
body in $\mathbb R^d$ can be covered by $2^d$ smaller positive
homothets and that $2^d$ are needed only for affine images of the cube.

For a convex body $K$ in $\mathbb R^d$, that is, a compact convex set
with nonempty interior, let $c(K)$ be the least integer $m$ for which
$m$ translates of $\lambda K$ cover $K$ for some $0<\lambda<1$.
A nonzero vector $u$ \emph{illuminates} a point $x\in K$ if
$x+\tau u\in\inter K$ for some $\tau>0$. Every direction thus
illuminates every interior point. Boltyanski~\cite{Bol}
proved that $c(K)$ is the least number of directions that illuminate
the boundary of $K$. Hadwiger~\cite{Had60} formulated illumination
in terms of exterior point sources. For the relation between these
formulations see Martini and Soltan~\cite[Section~2]{MS}.

In dimension three, Lassak~\cite{Las} proved that $c(K)\leq8$ when
$K$ is centrally symmetric. For arbitrary convex bodies in
$\mathbb R^3$, Prymak~\cite{Prymak} proved the bound fourteen and
Aiger, Har-Peled, and \v{Z}u\v{z}i\'c~\cite{AHPZ} proved the bound eight.
Whether parallelepipeds are the only three-dimensional convex bodies
that require eight directions remains open~\cite[Section~4]{AHPZ}.

Henceforth $K$ is a convex body in $\mathbb R^3$.
Two points $x$ and $y$ of $K$ are \emph{antipodal with respect to $K$}
if distinct parallel planes supporting $K$ pass through $x$ and $y$,
respectively.
Let $a(K)$ denote the largest cardinality of a set of points pairwise
antipodal with respect to $K$. No direction can point strictly into
both supporting halfspaces of such a pair of planes. Hence no
direction illuminates both points, and $a(K)\leq c(K)$
(see also Nasz\'odi~\cite[(1.1)]{Naszodi}). The eight vertices of a
parallelepiped are pairwise antipodal.

\begin{theorem}\label{thm:main}
Let $K$ be a three-dimensional convex body with $a(K)\geq5$.
Then $K$ is a parallelepiped or $c(K)\leq7$.
\end{theorem}

Thus among three-dimensional convex bodies $K$ with $a(K)\geq5$, the
bodies with $c(K)=8$ are precisely the parallelepipeds. To see that the bound seven is
attained, let $P_7$ be the convex hull of any seven vertices of $[0,1]^3$.
Any two of these vertices differ in some coordinate and therefore lie on
opposite supporting planes of $P_7$. Thus $a(P_7)\geq7$. From each vertex,
take the direction towards a fixed interior point of $P_7$. By convexity
these seven directions illuminate $P_7$, so $a(P_7)=c(P_7)=7$.

\begin{corollary}\label{cor:values}
Let $K$ be a three-dimensional convex body. If $a(K)=5$, then
$5\leq c(K)\leq7$. If $a(K)=6$, then $6\leq c(K)\leq7$.
If $a(K)=7$, then $c(K)=7$. Finally, $a(K)=8$ if and only if $K$
is a parallelepiped, in which case $c(K)=8$.
\end{corollary}
\begin{proof}
Suppose that $K$ contains eight pairwise antipodal points. By the
equality statement in the theorem of Danzer and Gr\"unbaum~\cite{DG},
these points are the vertices of a parallelepiped. After an affine
change of coordinates, their convex hull is the unit cube $[0,1]^3$.
Here and below, $e_1,e_2,e_3$ denote the coordinate unit vectors.
By antipodality, there is a nonconstant affine functional $f$ attaining its
minimum on $K$ at the origin and its maximum on $K$ at $e_1$.
For $j=2,3$, the cube vertices $e_j$ and $e_1+e_j$ belong to $K$.
The linear part of $f$ takes at $e_j$ the value
\begin{displaymath}
        f(e_j)-f(0)=f(e_1+e_j)-f(e_1).
\end{displaymath}
Minimality at $0$ makes this value nonnegative and maximality at
$e_1$ makes it nonpositive. Hence the two supporting planes for $f$
are $x_1=0$ and $x_1=1$. Applying the same argument to the other axes
gives $K\subseteq[0,1]^3$ and hence equality. Conversely, the eight
vertices of a cube are pairwise antipodal. Choosing one direction
towards the centre from each vertex illuminates the entire cube, as
follows from the convex combination argument in Section~\ref{sec:prelim}.
Thus $a(K)=c(K)=8$ for every parallelepiped $K$, by affine invariance. The other assertions follow from
Theorem~\ref{thm:main} and $a(K)\leq c(K)$.
\end{proof}

Livshyts and Tikhomirov~\cite[Theorem~1.1]{LT} proved that seven
directions suffice for every three-dimensional convex body sufficiently
close to the cube in the Banach--Mazur distance unless the body is a
parallelepiped. Wu, Zhang, and He~\cite{WZH} proved that if $K$
is the convex hull of two compact convex sets with empty interior
in $\mathbb R^3$, then $c(K)=8$ if and only if $K$ is a parallelepiped.

Klee~\cite[Problem~11]{Klee} asked how many pairwise antipodal points a
member of a given class of convex bodies can contain. For convex
bodies in $\mathbb R^d$, Danzer and Gr\"unbaum~\cite{DG} obtained
the sharp bound $2^d$. Sch\"urmann and
Swanepoel~\cite[Proposition~5.2 and Theorem~5.7]{SS} characterized
five-point antipodal sets in $\mathbb R^3$. They also showed that every
six-point antipodal set in $\mathbb R^3$ lies on two parallel planes,
with three points in each plane. Guo, He, Zhang, and Wu~\cite{GHZW} characterized the
three-dimensional polytopes whose vertex sets consist of five
pairwise antipodal points.

Let $S\subseteq K$ consist of five points pairwise antipodal with respect
to $K$ and put $P=\conv S$. By the planar case of the Danzer--Gr\"unbaum
theorem, $P$ is three-dimensional. The five points remain pairwise
antipodal with respect to $P$, and one direction for each vertex
suffices to illuminate $P$. Thus $c(P)=5$. The value of $c(K)$ can
change even when $S$ is kept fixed as a maximum antipodal set, as
Example~\ref{ex:fixedfive} shows. For each pair of points in $S$,
our hypothesis supplies two parallel supporting planes of $K$ through
the respective points. The slab between them contains all of $K$.
We use these slabs to control the parts of $\partial K$ outside $P$.

The proof of Theorem~\ref{thm:main} divides according to the affine
dependences among five points pairwise antipodal with respect to $K$.
If four points are coplanar, they are the vertices of a parallelogram.
The supporting planes through these vertices give a projection of $K$
onto the parallelogram, and those through the fifth point bound the
heights of its fibres (Proposition~\ref{prop:coplanar}). If every four
points are affinely independent, the segment joining two of them meets
the relative interior of the triangle spanned by the other three.
Projecting along the segment gives the three sectors considered in
Lemma~\ref{lem:sectors}. If $K$ is not a parallelepiped and $c(K)>7$,
the equality cases in that lemma force the cube configuration in
Proposition~\ref{prop:normalform}. Section~\ref{sec:finish} constructs
seven illuminating directions in this configuration.

\section{Illumination and parallel projections}\label{sec:prelim}
We denote the closed segment with endpoints $x$ and $y$ by $[x,y]$
and, for $x\ne y$, its relative interior by $(x,y)$. More generally,
$[x_1,\ldots,x_m]=\conv\{x_1,\ldots,x_m\}$. Illumination and
antipodality are invariant under invertible affine maps.

For $x,y\in K$, an affine functional \emph{witnesses the antipodality}
of $x$ and $y$ if it attains distinct extreme values on $K$, its
maximum at one of the two points and its minimum at the other. By changing the sign of the functional we can prescribe
which of $x$ and $y$ is a maximizer.

For a fixed direction $u$, the set of points of $K$ illuminated by
$u$ is relatively open in $K$. Indeed, if $x+\tau u\in\inter K$,
the same inclusion holds with $x$ replaced by any sufficiently near
point of $K$. We shall also use the effect of illumination on convex
combinations. Write $x=\sum_{i=1}^m\lambda_i x_i$ with $x_i\in K$,
$\lambda_i\geq0$ and $\sum_i\lambda_i=1$. If $\lambda_j>0$ and
$x_j+\tau u\in\inter K$, then
\begin{displaymath}
 x+\lambda_j\tau u
   =\lambda_j(x_j+\tau u)+\sum_{i\ne j}\lambda_i x_i
   \in\inter K.
\end{displaymath}
Thus any set of directions illuminating both endpoints of a segment
in $K$ illuminates that segment in $K$. In particular, a set of
directions illuminating every vertex of a polytope illuminates the
whole polytope. If one direction illuminates both endpoints of a
segment, the same sufficiently small positive step works at both
endpoints and hence on the entire segment.

Write $D=K-K$ and let $p_D$ be the norm with unit ball $D$.
For $x,y\in K$, a nonzero linear functional attains its maximum on $D$
at $x-y$ if and only if it attains its maximum on $K$ at $x$ and its
minimum on $K$ at $y$. Hence $x-y\in\partial D$ precisely when $x$
and $y$ are antipodal with respect to $K$.

The complementary case gives a common illuminating direction. Suppose
that $x-y\in\inter D$. Choose $\lambda>1$ so close to one that
$\lambda(x-y)=a-b$ for some $a,b\in K$. Fix $w\in\inter K$ and put
\begin{displaymath}
 x'=\lambda^{-1}a+(1-\lambda^{-1})w
 \qquad\text{and}\qquad
 y'=\lambda^{-1}b+(1-\lambda^{-1})w.
\end{displaymath}
Both points belong to $\inter K$ and $x'-y'=x-y$. Thus the same
translation $x'-x=y'-y$ moves $x$ and $y$ into $\inter K$. If this
vector is zero, $x$ and $y$ are already interior and any nonzero
direction illuminates both. Together with the opposite supporting
planes in the antipodal case, this proves that two points of $K$
admit a common illuminating direction precisely when
$x-y\in\inter D$.

A rectifiable arc $A\subseteq K$ of $p_D$-length strictly
less than one admits a single illuminating direction. In
\cite[Lemma~3.1]{AHPZ} the norm has unit ball $D/2$, so the length
of $A$ in that norm is twice its $p_D$-length. Choose the origin in
$\inter K$. By the cited lemma there exist $t\in\mathbb R^3$ and
$0<\lambda<1$ such that $A\subseteq t+\lambda K$. Translation by $-t$ then puts
$A$ in $\lambda K\subset\inter K$. If $t=0$, every point of $A$ is
already interior and any nonzero direction illuminates it.

Let $\pi$ be an affine map from $\mathbb R^3$ onto a plane.
The \emph{fibre of $K$ over $q$} is $K\cap\pi^{-1}(\{q\})$, where
$q\in\pi K$. The map $\pi$ is a parallel projection along the kernel of
its linear part, followed by an affine isomorphism between two planes.
Interiors in the image plane are taken relative to that plane. Then
$\pi(\inter K)=\inter(\pi K)$. The inclusion from left to right
follows because $\pi$ is open. For the reverse inclusion, fix
$w\in\inter K$ and $q\in\inter(\pi K)$. If $q\ne\pi(w)$, extend
the segment from $\pi(w)$ through $q$ to a point $r\in\pi K$ strictly
beyond $q$. Choose $y\in K$ with $\pi(y)=r$. The open segment $(w,y)$
lies in $\inter K$, and one of its points projects to $q$. If
$q=\pi(w)$, take $w$ itself.

Suppose that a parallel projection of $K$ is a parallelogram.
Choose affine coordinates with the direction of projection vertical
and the image of $K$ equal to $Q=[0,1]^2$. Thus $\pi(p,z)=p$. For
each $p\in Q$, define the functions $\alpha$ and $\beta$ by
\begin{displaymath}
 K\cap\pi^{-1}(\{p\})=\{p\}\times[\alpha(p),\beta(p)].
\end{displaymath}
The lower endpoint function $\alpha$ is convex and the upper endpoint
function $\beta$ is concave. Both are continuous, including at the
boundary of $Q$. Compactness of $K$ gives lower semicontinuity of
$\alpha$ and upper semicontinuity of $\beta$. For the reverse bounds
at $p$, take a finite triangulation of $Q$ having $p$ as a vertex.
Every $q\in Q$ sufficiently near $p$ belongs to a triangle incident
with $p$. On that triangle the affine interpolation of the three
vertex values of $\alpha$ bounds $\alpha(q)$ from above, and tends
to $\alpha(p)$ as $q\to p$. The affine interpolation of the vertex
values of $\beta$ gives the lower bound for $\beta(q)$ in the same way.
In particular,
\begin{displaymath}
 \inter K=\left\{(p,z)\ \middle\vert\ p\in\inter Q
                 \text{ and }\alpha(p)<z<\beta(p)\right\}.
\end{displaymath}
The continuous concave function $\beta-\alpha$ is nonnegative and is
positive somewhere because $K$ has nonempty interior. Concavity
therefore gives $\beta-\alpha>0$ throughout $\inter Q$.
If $\beta-\alpha$ vanishes at a relative interior point of a side,
it vanishes on the whole side. Indeed, for every other point $q$ of
the side, the zero lies strictly between $q$ and some point $r$ of
that side. Concavity and nonnegativity then force
$(\beta-\alpha)(q)=0$. On such a side the endpoint functions coincide. Their common restriction is both convex and concave,
hence affine. The part of $K$ projecting to the side is then the
segment joining the unique points of $K$ over its endpoints.

\begin{lemma}\label{lem:tilt}
Let $K$ project onto $Q=[0,1]^2$ and let $\alpha$ and $\beta$ be the lower
and upper endpoint functions of its vertical fibres. Let $U$ be a finite
set of directions. For $1\leq j\leq m$ let
$h_j\in\mathbb R^2$ and $\sigma_j\in\{-1,1\}$. Suppose that for
every $(p,z)\in\partial K$ unilluminated by $U$ there is an index $j$
for which both of the following conditions hold.
\begin{enumerate}
\item $p+\tau h_j\in\inter Q$ for all sufficiently small $\tau>0$.
\item There exists $\delta>0$ such that
      $\alpha(p)<z+\delta\sigma_j<\beta(p)$.
\end{enumerate}
Then, for every sufficiently small $\varepsilon>0$, the directions
in $U$ together with $(\varepsilon h_j,\sigma_j)$ for $1\leq j\leq m$
illuminate $K$.
\end{lemma}
\begin{proof}
Let $R$ be the set of boundary points unilluminated by $U$. It is
compact, since illumination by each fixed direction is relatively
open. We may assume that $R$ is nonempty. For $a=(p,z)\in R$ choose
$j$ and $\delta$ as in the hypotheses. We show that this same $j$
and this same step $\delta$ work throughout a neighbourhood of $a$
in $R$ for every sufficiently small $\varepsilon>0$.

For $(p',z')\in R$ the step in direction $(\varepsilon h_j,\sigma_j)$
ends at $(q',z'+\delta\sigma_j)$, where
$q'=p'+\delta\varepsilon h_j$. For every side of $Q$ containing $p$,
the first hypothesis says that $h_j$ points strictly into its supporting
halfplane. Since $p'\in Q$, the corresponding inequality is strict
at $q'$ for every $\varepsilon>0$. Each remaining side inequality is
already strict at $p$, so it stays strict when $p'$ is near $p$ and
$\varepsilon$ is small. Hence $q'\in\inter Q$. The second hypothesis
and continuity of $\alpha$ and $\beta$ give
\begin{displaymath}
             \alpha(q')<z'+\delta\sigma_j<\beta(q')
\end{displaymath}
whenever $(p',z')$ is sufficiently near $a$ and $\varepsilon$ is
sufficiently small. The endpoint is therefore in $\inter K$.
We have obtained a relative neighbourhood $N_a$ of $a$ in $R$ and a
number $\varepsilon_a>0$ for which this construction works at every
point of $N_a$ for all $0<\varepsilon<\varepsilon_a$. Finitely many
of these neighbourhoods cover $R$. Taking the minimum of their
thresholds gives a single positive threshold for $R$.
\end{proof}
\section{Two consequences of a parallelogram projection}\label{sec:square}

As in Section~\ref{sec:prelim}, we write $Q=[0,1]^2$ for the image of
$K$ in affine projection coordinates $(p,z)$ and $\alpha(p)$ and
$\beta(p)$ for the heights of the endpoints of the fibre over $p$.

\begin{lemma}\label{lem:corner}
Let the image of a three-dimensional convex body $K$ under a parallel
projection be a parallelogram $Q$. If the fibre of $K$ over some vertex of $Q$ has positive length,
then $K$ is a parallelepiped or $c(K)\leq7$.
\end{lemma}

\begin{proof}
Let $A$ be the set of
vertices of $Q$ at which the fibre has distinct endpoints antipodal
with respect to $K$. Each fibre over a vertex in $A$ is a longest
vertical chord of $K$. Indeed, an affine
functional attaining its extreme values at the two endpoints has
nonzero vertical coefficient, and a longer chord would give a larger
difference of its values.

Suppose first that two adjacent vertices belong to $A$. Their fibres
then have the same length. Choose an affine functional with minimum zero and maximum one on
$K$, attained at the lower and upper endpoints of the first fibre,
respectively, and use it as the new height coordinate. The second
fibre has the same vertical displacement as the first. The difference
of the new heights along that fibre is therefore also one, so its
endpoint heights are zero and one. In these coordinates $K$ is contained in the
unit cube and contains one whole face, the convex hull of these two
fibres. It meets the opposite face since its projection is $Q$.
Permuting and, if necessary, reflecting coordinates, we may take the
whole face to be $Q\times\{0\}$ and its opposite face to be at height
one. In these coordinates let $\pi$ denote projection onto the base.
If $K$ contains all four vertices of the
upper face, then $K$ is the cube. Otherwise, by a symmetry of $Q$, we
may assume that $(0,0,1)\notin K$. The vertical fibre over $(0,0)$ has length strictly less
than one. The vertical unit vector belongs to $K-K$ since each point
of $K$ at height one lies above a point of the base. The endpoints of the fibre over $(0,0)$
have difference $\lambda e_3$ for some $0\leq\lambda<1$. The vector
$\lambda e_3$ lies in $\inter(K-K)$ because $0\in\inter(K-K)$
and $e_3\in K-K$. Thus a single direction illuminates this fibre. Choose one illuminating direction for each of the other three
vertices of the base $Q\times\{0\}$. By the convex combination argument
in Section~\ref{sec:prelim}, the four directions illuminate the whole
base as well as the fibre over $(0,0)$.

If any boundary points remain, they form a compact set $R$ at positive
height whose projection avoids $(0,0)$. At every point of $\pi(R)$ at
least one of $(1,-1)$, $(-1,1)$ and $(-1,-1)$ points strictly into
$Q$. There is a common $\eta>0$ such that for every $p\in\pi(R)$
one of these vectors $h$ satisfies $p+\tau h\in\inter Q$ for
$0<\tau\leq\eta$. Indeed, each point admits one strict positive step,
which works in a relative neighbourhood, and convexity permits all
smaller positive steps. Take a finite subcover. Fix
$0<\varepsilon<\eta$. From $(p,z)\in R$ the vector $(\varepsilon h,-1)$
leads at time $z$ to a point $b$ of $\inter Q\times\{0\}$.
The open segment from $(p,z)$ to $b$
lies in the interior of the pyramid with base $Q\times\{0\}$ and apex
$(p,z)$. Indeed, a supporting plane of the pyramid through a point of this
open segment would contain both $(p,z)$ and $b$. As $b$ is in the relative
interior of the base, the plane would contain the entire base as well,
which is impossible since the apex has positive height. Thus the ray
enters $\inter K$ before it reaches height zero. The three additional
directions give the claimed bound in this case.

Return now to the original projection and suppose that no two vertices
of $A$ are adjacent. Then $A$ is empty, consists of a single vertex,
or consists of two opposite vertices. If $A$ is nonempty, put $V=A$. Otherwise
take for $V$ a singleton consisting of a vertex whose fibre has positive
length. For each vertex outside $V$ one direction illuminates its entire
fibre, by the common-direction criterion of Section~\ref{sec:prelim}
if its endpoints are distinct, and by taking a direction towards an
interior point of $K$ if the fibre is a singleton.
There are at most three such directions. Let $h$ be a vector from one
vertex in $V$ to the centre of $Q$. At each vertex in $V$, one of $h$
and $-h$ points strictly into the square. The same holds on the
relative interior of each side, since $h$ is parallel to a diagonal.

Take the fixed directions chosen for vertices outside $V$ as $U$ in
Lemma~\ref{lem:tilt} and take the four pairs
$(h,1)$, $(h,-1)$, $(-h,1)$ and $(-h,-1)$. A point unilluminated by $U$ projects
either to a point with a positive-length fibre or to the relative
interior of a side with zero fibre length. In the latter case the
part of $K$ projecting onto the side is a segment and both endpoints lie over
vertices outside $V$. The fixed directions already illuminate this
segment. In the former case choose the vertical sign to move the height
strictly between the endpoints of the fibre. Over $\inter Q$ either
horizontal sign is admissible. Over the relative interior of a side
or a vertex in $V$, choose the sign of $h$ pointing strictly into
the square. Thus both conditions of Lemma~\ref{lem:tilt} hold for the
same pair. The four perturbed directions and at most three directions
in $U$ give the assertion.
\end{proof}

\begin{lemma}\label{lem:square}
Let $K$ be a three-dimensional convex body with
$\{(0,0,0),(1,1,1)\}\subseteq K\subseteq[0,1]^3$. Suppose that the
projection of $K$ onto the first two coordinates is $[0,1]^2$ and
that $D=K-K$ contains $e_1,e_2,e_3$.
Then $K$ is a parallelepiped or $c(K)\leq7$.
\end{lemma}

\begin{proof}
By Lemma~\ref{lem:corner} we may assume the four vertex fibres are
singletons. Write $\tau$ and $\sigma$ for the heights at $(1,0)$ and
$(0,1)$, respectively. We seek an arc through three of the four
points over the vertices of $Q$ whose $p_D$-length is less than three.
Such an arc splits into three subarcs of length less than one, each
illuminated by a single direction by the short-arc estimate in
Section~\ref{sec:prelim}.

Along the two sides incident with $(0,0)$,
consider the graphs of the lower height $\alpha$. Along each side the lower height is nondecreasing as the horizontal
coordinate increases from zero to one, since its restriction to the side is
convex and attains its minimum at $(0,0)$. The arc made up of both graphs
has length $2+\tau+\sigma$ in the $\ell_1$ norm. Along the two sides
terminating at $(1,1)$ use the upper height $\beta$. Each restriction
is concave, ends at one and is bounded above by one, so is
nondecreasing toward $(1,1)$. The upper arc consequently has $\ell_1$-length $4-\tau-\sigma$.

Since $D$ contains the
positive and negative coordinate unit vectors,
$p_D(x)\leq\|x\|_1$. If $\tau+\sigma\ne1$, one of the two arcs thus
has $p_D$-length less than three. For $\tau+\sigma=1$ we prove a
strict improvement on the lower arc. Interchanging the horizontal
coordinates if needed, assume $\tau>0$. Let
$\varphi(\xi)=\alpha(\xi,0)$ for $0\leq\xi\leq1$.
Since $(1,0,\tau)\in D$, a displacement $(\eta,0,\zeta)$ along this graph
with $\eta\geq0$ and $\zeta\geq0$ satisfies
\begin{displaymath}
 p_D(\eta,0,\zeta)\leq \eta+\zeta-\min\{\tau\eta,\zeta\}.
\end{displaymath}
Indeed, put $\gamma=\min\{\eta,\zeta/\tau\}$ and write
\begin{displaymath}
 (\eta,0,\zeta)=\gamma(1,0,\tau)+(\eta-\gamma)e_1
                  +(\zeta-\gamma\tau)e_3.
\end{displaymath}
All three coefficients are nonnegative and all three vectors on the
right belong to $D$. The triangle inequality therefore bounds the norm
of the increment by the sum of the coefficients, $\eta+\zeta-\gamma\tau$.

Since $\varphi(0)=0$ and $\varphi(1)=\tau>0$, continuity gives
$0<\xi<1$ with $\varphi(\xi)=\tau/2$. By convexity, the slope of every
secant over $[\xi,1]$ is at least
$(\varphi(\xi)-\varphi(0))/\xi=\tau/(2\xi)\geq\tau/2$.
Hence, for every graph increment over $[\xi,1]$, taken in order
of increasing first coordinate, $\zeta\geq\tau\eta/2$. The $p_D$-length
of that increment is less than its $\ell_1$-length by at least $\tau\eta/2$.
Refine any partition of the lower arc to include the point over $(0,0)$
and the point $(\xi,0,\varphi(\xi))$. The horizontal increments over
$[\xi,1]$ sum to $1-\xi$, and all remaining increments satisfy
$p_D\leq\|\cdot\|_1$. Since the lower arc has $\ell_1$-length three,
the $p_D$-length of the refined polygonal line is at most
$3-\tau(1-\xi)/2$. The triangle inequality gives the same bound for
the original partition. Taking the supremum over all partitions proves
that the lower arc has $p_D$-length strictly less than three.

If necessary, apply the reflection $x\mapsto(1,1,1)-x$ to $K$.
It sends the upper arc of $K$ to the lower arc of its image and
preserves $p_D$-length. We may therefore suppose that the lower arc
has $p_D$-length less than three. Divide this arc into three closed
subarcs of equal $p_D$-length and choose one direction illuminating
each subarc. Add one illuminating direction for the point above $(1,1)$. The resulting four directions illuminate all
four vertex fibres and the two lower graphs incident with $(0,0)$.

Put $h=(1,1)$. Use the four directions just chosen as $U$ in
Lemma~\ref{lem:tilt}, with the three pairs
$(h,-1)$, $(-h,-1)$ and $(-h,1)$. If the part of $K$ projecting
onto a side is a segment, the fixed directions illuminate its two
endpoints and hence the whole segment. Above an interior
point of any other side incident with $(0,0)$, a missed point is
strictly above the lower endpoint of the fibre. A sufficiently
small downward step places the height strictly between the two
endpoints, and the horizontal vector $h$ points strictly into $Q$ there. On the relative interior of either of the two remaining sides, $-h$ points
strictly into $Q$, and both vertical signs are available. Over $\inter Q$ either vertical sign can be paired with $-h$. The three resulting
directions, together with the four fixed directions, illuminate $K$.
\end{proof}
\section{Four coplanar points}\label{sec:coplanar}

\begin{proposition}\label{prop:coplanar}
Let $K$ be a three-dimensional convex body containing five points
that are pairwise antipodal with respect to $K$. If four of the five
points are coplanar, then $K$ is a parallelepiped or $c(K)\leq7$.
\end{proposition}

\begin{proof}
Let $H$ be a plane containing four of the points, and let $P$ be their
convex hull. For each pair of these points, the restriction to $H$ of
an affine functional witnessing their antipodality in $K$ still takes
distinct extreme values on $P$ at that pair. The four points are
therefore pairwise antipodal in $P$. Since an antipodal set on a line
has at most two members, $P$ has dimension two. By the planar
Danzer--Gr\"unbaum theorem~\cite{DG}, the four points are the vertices
of a parallelogram. The fifth point lies outside $H$, since the same
theorem bounds the cardinality of a planar antipodal set by four.

Write the vertices of $P$ as $o$, $o+u$, $o+w$ and $o+u+w$. Choose
an affine functional $f$ with minimum zero on $K$ at $o$ and maximum
one on $K$ at $o+u$. Since $f(o+u+w)-f(o+w)=1$, it follows that
$f(o+w)=0$. Interchanging $u$ and $w$ yields an affine functional $g$
with minimum zero on $K$ at $o$ and maximum one at $o+w$, and with
$g(o+u)=0$. Use $f$ and $g$ as horizontal coordinates. For the height
$z$, take the affine functional that vanishes on $H$ and takes the
value one at the fifth point. The restrictions of $f$ and $g$ to
$H$ have linearly independent linear parts, and $z$ is nonconstant
and vanishes on $H$. These choices give affine coordinates on
$\mathbb R^3$. Thus, with $Q=[0,1]^2$, we have
\begin{displaymath}
 Q\times\{0\}\subseteq K\subseteq Q\times\mathbb R
 \quad\text{and}\quad (p,1)\in K
\end{displaymath}
for some $p\in Q$. If the fibre over any vertex of $Q$ contains a
nondegenerate segment, Lemma~\ref{lem:corner} gives the assertion.
Henceforth each of these fibres consists of its point of height zero.

We first show that $K$ lies between the planes $z=-1$ and $z=1$.
If the section at height $-1$ contains at least two points, equality
in the lower bound will give a second projection onto a parallelogram,
to which Lemma~\ref{lem:corner} applies.

For a vertex $v=(v_1,v_2)$ of $Q$, put
$\delta_i^v(q)=|q_i-v_i|$ for $q\in Q$ and $i\in\{1,2\}$. Each of
these two functions is affine on $Q$. By antipodality there is an affine
functional $F_v$ attaining its minimum $0$ on $K$ at $(v,0)$ and its
maximum $\lambda_v>0$ at $(p,1)$. Write
\begin{displaymath}
 F_v(q,z)=\alpha\delta_1^v(q)+\beta\delta_2^v(q)+\gamma z,
\end{displaymath}
where $\alpha$, $\beta$ and $\gamma$ are the coefficients of this
particular $F_v$. Evaluating $F_v$ at the two vertices adjacent to
$(v,0)$ in $Q\times\{0\}$ gives $\alpha\geq0$ and $\beta\geq0$. At the
opposite vertex its value is $\alpha+\beta\leq F_v(p,1)$.
Consequently
\begin{equation}\label{eq:coplanar-height}
 \gamma\geq \alpha\bigl(1-\delta_1^v(p)\bigr)
                  +\beta\bigl(1-\delta_2^v(p)\bigr).
\end{equation}
If $v_i=p_i$ whenever $p_i\in\{0,1\}$, both factors on the right of
\eqref{eq:coplanar-height} are positive. It follows that $\gamma>0$ if either $\alpha$ or $\beta$ is positive.
If $\alpha=\beta=0$, then $\gamma=F_v(p,1)=\lambda_v>0$ as well.

Fix $(q,z)\in K$. For the upper bound choose the vertex $v$ so that
$\delta_i^v(q)\geq\delta_i^v(p)$ for both indices. Namely, take $v_i=0$
if $q_i>p_i$ and $v_i=1$ if $q_i<p_i$. When $q_i=p_i$, either
endpoint gives equality, and we take $v_i=p_i$ whenever $p_i\in\{0,1\}$.
Thus $v_i=p_i$ at each endpoint coordinate of $p$, so $\gamma>0$.
The horizontal part of $F_v$ at $q$ is at least its value at $p$.
Since $F_v(q,z)\leq F_v(p,1)$, we obtain $z\leq1$.

For the lower bound let $p^*=(1-p_1,1-p_2)$ be the reflection of
$p$ in the centre of $Q$. We now choose $v$ so that
$\delta_i^v(q)\leq\delta_i^v(p^*)$ for both indices. Take $v_i=0$ if
$q_i<p_i^*$ and $v_i=1$ if $q_i>p_i^*$. When $q_i=p_i^*$, either
endpoint gives equality, and we again take $v_i=p_i$ whenever
$p_i\in\{0,1\}$. This choice also gives $\gamma>0$. Since
$\delta_i^v(p^*)=1-\delta_i^v(p)$, we have
\begin{displaymath}
  1-\delta_i^v(p)-\delta_i^v(q)
    =\delta_i^v(p^*)-\delta_i^v(q)=|p_i^*-q_i|.
\end{displaymath}
Since $F_v(q,z)\geq0$, these bounds and \eqref{eq:coplanar-height} give
\begin{equation}\label{eq:coplanar-lower}
 -\gamma z\leq \alpha\delta_1^v(q)+\beta\delta_2^v(q)
 \leq \alpha\bigl(1-\delta_1^v(p)\bigr)+\beta\bigl(1-\delta_2^v(p)\bigr)
 \leq\gamma.
\end{equation}
Dividing by $\gamma>0$ gives $z\geq-1$.

Let $B=\left\{q\in Q\middle\vert(q,-1)\in K\right\}$ be the horizontal
projection of the section of $K$ at height $-1$. Suppose first that
$B$ has at least two points and choose $q\in B$ with $q\ne p^*$.
For the vertex $v$ chosen for the lower bound, the two ends of
\eqref{eq:coplanar-lower} are equal at $z=-1$. Equality in the middle
inequality gives
\begin{displaymath}
  \alpha|p_1^*-q_1|+\beta|p_2^*-q_2|=0.
\end{displaymath}
At least one of $\alpha$ and $\beta$ is positive, since the common value
in \eqref{eq:coplanar-lower} is $\gamma>0$. Thus $q$ and $p^*$ agree
in at least one coordinate. Since $q\ne p^*$, they agree in exactly one.
Interchanging coordinates if necessary, we may assume that $q_1=p_1^*$
and $q_2\ne p_2^*$.

Fix the endpoint $j$ chosen for the second coordinate in the lower bound.
Since $q_2\ne p_2^*$, we have $|q_2-j|<|p_2^*-j|$.
In the first coordinate $q_1=p_1^*$, so either endpoint gives
$\delta_1^v(q)=\delta_1^v(p^*)=1-\delta_1^v(p)$. Thus
\eqref{eq:coplanar-lower} holds for both $v=(0,j)$ and $v=(1,j)$.
At $z=-1$
the two ends of the chain agree, including when $\gamma=0$. Thus the
coefficient $\beta$ in each functional vanishes, since the second
coordinate inequality is strict. Equality in the last inequality gives
$\gamma=\alpha(1-\delta_1^v(p))$. Since $\lambda_v>0$ we have $\alpha>0$,
and $F_v(p,1)=\alpha$. Dividing the bounds $0\leq F_v\leq\lambda_v=\alpha$ by $\alpha$,
and taking the complementary functional $1-F_v/\alpha$ for $v=(1,j)$,
gives, for every $(q',z)\in K$,
\begin{displaymath}
 0\leq X=q'_1+(1-p_1)z\leq1
 \quad\text{and}\quad
 0\leq Y=q'_1-p_1 z\leq1.
\end{displaymath}
Since $X-Y=z$ and $Y=q'_1-p_1z$, the map $(q',z)\mapsto(X,Y)$
has rank two. Under this projection
$(p,1)$ and $(q,-1)$ map to $(1,0)$ and $(0,1)$, respectively.
The two edges of $Q\times\{0\}$ with first coordinate zero and one map to
$(0,0)$ and $(1,1)$, respectively. The image of $K$ is convex, lies in $[0,1]^2$ and contains its four
vertices. It is therefore the entire square. The fibre over $(0,0)$
contains an edge of $Q\times\{0\}$. Lemma~\ref{lem:corner}
applies.

It remains to consider $B$ empty or a singleton. In the latter case
fix one direction illuminating the unique point of $K$ at height $-1$.
If $B$ is empty, use no direction at this stage. The part of $\partial K$
still to be illuminated is compact, since illumination by a fixed
direction is relatively open. If this part is empty there is nothing
further to prove. Otherwise its heights are bounded below by $-\eta$
for some $0\leq\eta<1$.

Put $o_Q=(1/2,1/2)$ and choose $\varepsilon>0$ such that
$\eta(1+\varepsilon)<1$. For every vertex $v$ of $Q$ take the direction
$(h_v,1)$, where
\begin{displaymath}
 h_v=p-v+\varepsilon(o_Q-v).
\end{displaymath}
This direction illuminates $(v,0)$. Indeed, for all sufficiently small
$\tau>0$, its endpoint is the convex combination of $(p,1)$ and
\begin{displaymath}
 \left(v+\frac{\tau\varepsilon}{1-\tau}(o_Q-v),0\right)
\end{displaymath}
with respective coefficients $\tau$ and $1-\tau$. The second point
lies in the relative interior of the base of the pyramid
$\conv((Q\times\{0\})\cup\{(p,1)\})$. Hence the endpoint belongs to
the interior of that pyramid. The four directions also illuminate every
boundary point of $K$ in $Q\times\{0\}$, by expressing it as a convex
combination of the four vertices and moving one summand of positive
weight into $\inter K$.

Let $(q,-\sigma)$ be a remaining point with $0<\sigma\leq\eta$.
At time $\sigma$ in direction $(h_v,1)$ it reaches the plane of $Q$.
For each $i$ the two possible $i$th coordinates there are
\begin{displaymath}
 q_i+\sigma(p_i+\varepsilon/2)
 \quad\text{and}\quad
 q_i+\sigma(p_i-1-\varepsilon/2).
\end{displaymath}
The first number is positive and the second is less than one. Since
the first exceeds the second by $\sigma(1+\varepsilon)<1$, at least
one belongs to $(0,1)$. For each $i$ choose $v_i$ to give such a
coordinate. The resulting vertex $v$ gives an endpoint in
$\inter Q\times\{0\}$. The open segment from the original point to
this endpoint is in the interior of the pyramid spanned by the point
and $Q\times\{0\}$. This proves illumination at every negative height.

The remaining compact set consists of points $(q,z)$ with $0<z\leq1$.
Its projection misses the four vertices of $Q$, whose fibres were
singletons and have already been illuminated. Put $h=(1,1)$. Each projected point belongs to $\inter Q$ or to
the relative interior of a side. At such a point one of $h$ and $-h$
enters $\inter Q$ in a positive step. The same step and sign work on a
relative neighbourhood in $Q$, and all smaller positive steps work by
convexity. A finite subcover yields a common $\tau_0>0$ such that
at every point of the projection one sign works for all steps in
$(0,\tau_0]$. Choose $0<\tau\leq\tau_0$. For every remaining point $(q,z)$ there is a sign
$\sigma\in\{-1,1\}$ such that $q+\sigma\tau zh\in\inter Q$, since
$0<\tau z\leq\tau_0$. The direction $(\sigma\tau h,-1)$ therefore takes $(q,z)$ to
$(q+\sigma\tau zh,0)\in\inter Q\times\{0\}$ at time $z$. As in the preceding paragraph,
the open segment to this endpoint is interior to $K$. This argument also
applies when the plane of $Q$ supports $K$, since the ray enters the open
pyramid before reaching height zero. We have used
at most one initial direction, four upward directions and two downward
directions.
\end{proof}
\section{Five points in general position}\label{sec:reduction}

Let $S\subset K$ consist of five points that are pairwise antipodal
with respect to $K$, and suppose that every four points of $S$ are
affinely independent. Each point of $S$ is a vertex of $\conv S$.
Indeed, suppose that $x\in S$ is a convex combination of the other
four points, and let $y$ occur with positive coefficient. Choose an
affine functional $g$ with minimum $g(x)$ and maximum $g(y)>g(x)$ on
$K$. Applying $g$ to the convex combination would then express $g(x)$ as a weighted average strictly greater than
its minimum $g(x)$.

The five points have a unique affine dependence up to multiplication
by a nonzero scalar. All five coefficients are nonzero by affine
independence of every four points. Neither sign can occur just once,
since a coefficient of that sign would express one vertex as a convex
combination of the others. Hence the Radon partition consists of a
pair $\{d,e\}$ and a triple $\{b_1,b_2,b_3\}$. Normalizing the two
convex combinations and interchanging $d$ and $e$ if necessary gives
\begin{equation}\label{eq:radon}
 (1-\rho)d+\rho e=\sum_{i=1}^{3}\lambda_i b_i,
 \qquad 0<\rho\leq\tfrac12,\quad
 \lambda_i>0,\quad\text{and}\quad\sum_{i=1}^{3}\lambda_i=1.
\end{equation}
The common point of the two convex combinations belongs to the
interior of the convex hull of the five points. In fact, the average
of the two combinations expresses it with all five coefficients
positive. A supporting plane through this point would contain all
five points. Joining the common point to $d$ and to $e$ gives
$(d,e)\subset\inter K$. An affine functional witnessing the antipodality of $d$ and $e$,
chosen with its maximum at $e$, is strictly increasing along the line from $d$ to $e$.
Consequently $K\cap\operatorname{aff}\{d,e\}=[d,e]$.

Let $\pi$ be an affine projection parallel to $e-d$ onto a plane,
and take $\pi(d)=\pi(e)$ as its origin. Put $u_i=\pi(b_i)$.
If $u_i$ and $u_j$ lay on a common line through the origin, its
inverse image would be a plane containing $d,e,b_i,b_j$. Hence any
two of the vectors $u_1,u_2,u_3$ are linearly independent.
Applying $\pi$ to \eqref{eq:radon} gives
$\sum_{i=1}^3\lambda_i u_i=0$ with all $\lambda_i>0$. The origin
therefore lies in the interior of the triangle with vertices
$u_1,u_2,u_3$. Thus the three closed cones
\begin{displaymath}
 C_{ij}=-\operatorname{pos}\{u_i,u_j\},
 \qquad (i,j)\in\{(1,2),(2,3),(3,1)\},
\end{displaymath}
cover the projection plane and have pairwise disjoint interiors.
Here $\operatorname{pos}\{u_i,u_j\}$ is the set of nonnegative linear
combinations of $u_i$ and $u_j$. For any two distinct indices we use
$C_{ji}=C_{ij}$, retaining the order of the indices when assigning
coordinates.

For distinct indices $i$ and $j$, there is a unique affine functional
$f_{ij}$ specified by
\begin{equation}\label{eq:slab}
 f_{ij}(d)=f_{ij}(b_i)=0
 \qquad\text{and}\qquad
 f_{ij}(e)=f_{ij}(b_j)=1.
\end{equation}
We write $i\to j$ when $0\leq f_{ij}\leq1$ on $K$. In that case
the two level planes in \eqref{eq:slab} are opposite supporting
planes of $K$. If an affine functional $g$ satisfies $g(d)\ne g(e)$,
its normalization at $d$ and $e$ will mean
\begin{displaymath}
        \widehat g(x)=\frac{g(x)-g(d)}{g(e)-g(d)}.
\end{displaymath}
This normalization gives $\widehat g(d)=0$ and $\widehat g(e)=1$
regardless of which of $g(d)$ and $g(e)$ is larger.

For a fixed ordered pair $(i,j)$ of distinct indices choose affine coordinates
$(X,Y,Z)$ in which
\begin{displaymath}
 d=(0,0,-1/2),\qquad e=(0,0,1/2),\qquad
 b_i=(1,0,0)\qquad\text{and}\qquad b_j=(0,1,0).
\end{displaymath}
In these coordinates the points above $C_{ij}$ have the form
$(-\alpha,-\beta,Z)$ with $\alpha\geq0$ and $\beta\geq0$.

\begin{lemma}\label{lem:sectors}
Let the five points of $K$ in \eqref{eq:radon} be pairwise antipodal
with respect to $K$, with every four affinely independent. Suppose
that $K$ is not a parallelepiped and $c(K)>7$.
Fix distinct indices $i$ and $j$ and use the coordinates just
defined for $(i,j)$.
\begin{enumerate}
\item\label{part:sector-bound} Every point $(-\alpha,-\beta,Z)$ of $K$ above $C_{ij}$ satisfies
\begin{equation}\label{eq:sector}
                2|Z|+|\alpha-\beta|\leq1 .
\end{equation}
This inequality is strict if $\alpha=\beta>0$.
\item\label{part:sector-light} Let $F$ be a compact subset of $K$ above
$C_{ij}$ with $0\notin\pi(F)$. Put
\begin{displaymath}
 v_\varepsilon=(1+\varepsilon,1,0)
 \qquad\text{and}\qquad w_\varepsilon=(1,1+\varepsilon,0).
\end{displaymath}
There exists $\varepsilon_0>0$ such that the following assertions
hold for every $0<\varepsilon<\varepsilon_0$.
The direction $v_\varepsilon$ illuminates every point of $F$ with
$\alpha\geq\beta$, and $w_\varepsilon$ illuminates every point of $F$
with $\beta\geq\alpha$. If \eqref{eq:sector} is strict at every point of
$F$ with $\beta\geq\alpha$, then $v_\varepsilon$ illuminates all of $F$.
If it is strict at every point of $F$ with $\alpha\geq\beta$, then
$w_\varepsilon$ illuminates all of $F$.
\item\label{part:sector-equality} Equality in \eqref{eq:sector} occurs at a point with
$\alpha>\beta>0$ and at a point with $\beta>\alpha>0$. At least one
of $i\to j$ and $j\to i$ holds. Suppose that $i\to j$ holds and
$j\to i$ fails. For every nonconstant affine functional $g$ attaining
its maximum on $K$ at $e$ and its minimum at $b_i$, one has
$\widehat g=f_{ij}$. The same identity holds for every nonconstant
affine functional $g$ attaining its maximum on $K$ at $d$ and its
minimum at $b_j$. Since $\widehat{(-g)}=\widehat g$, the identity
also holds if the maximum and the minimum are interchanged in either
pair.
\end{enumerate}
\end{lemma}

\begin{proof}
Let $g$ be any nonconstant affine functional with maximum on $K$ at
$e$ and minimum at $b_i$. Since $(d,e)\subset\inter K$, we have
$g(d)<g(e)$. Put $G=2\widehat g-1$, so that $G(e)=1$ and $G(d)=-1$.
In the coordinates for $(i,j)$ we have
$G(X,Y,Z)=\mu X+\nu Y+2Z$. Since $b_i$ minimizes $G$ on $K$,
$\mu=G(b_i)\leq G(d)=-1$. Since $e$ maximizes $G$ on $K$,
$\nu=G(b_j)\leq1$. At a point $(-\alpha,-\beta,Z)\in K$ above
$C_{ij}$ the inequality $G(-\alpha,-\beta,Z)\leq1$ now gives
\begin{displaymath}
              2Z\leq 1+\alpha\mu+\beta\nu
                    \leq 1-\alpha+\beta .
\end{displaymath}
Taking a functional with maximum at $d$ and minimum at $b_i$ gives
$-2Z\leq1-\alpha+\beta$. Interchanging the two base points gives
$2Z\leq1+\alpha-\beta$ and $-2Z\leq1+\alpha-\beta$. Together they
give \eqref{eq:sector}.

Let $p=(-\alpha,-\beta,Z)\in K$ lie above the interior of $C_{ij}$,
so that $\alpha>0$ and $\beta>0$. If
$2Z=1-\alpha+\beta$, both inequalities in
$2Z\leq1+\alpha\mu+\beta\nu\leq1-\alpha+\beta$ are equalities. Thus $G(p)=1$, $\mu=-1$ and $\nu=1$. Evaluating
$\widehat g=(G+1)/2$ at $d,e,b_i,b_j$ gives $\widehat g=f_{ij}$
by \eqref{eq:slab}, and $\widehat g(p)=1$. In particular the entire
range of $\widehat g$ on $K$ is $[0,1]$.

Table~\ref{tab:sectorcases} records the four equality cases for
a point $p$ with $\alpha\beta>0$. In each row, $g$ may be any
nonconstant affine functional attaining its extrema on $K$ at the two
points specified.
For the second row, choose $g$ with maximum at $d$ and minimum at $b_i$.
Here $g(d)>g(e)$. Put $H=1-2\widehat g$, so that $H(d)=1$ and $H(e)=-1$.
Writing $H=\mu X+\nu Y-2Z$ gives $\mu\leq-1$ and $\nu\leq1$ as before.
Equality $-2Z=1-\alpha+\beta$ forces $\mu=-1$, $\nu=1$, and $H(p)=1$.
Thus $\widehat g=(1+X-Y+2Z)/2=f_{ji}$ and $\widehat g(p)=0$.
Interchanging $b_i$ and $b_j$ in the first two rows gives the last two.
Whenever two row conditions hold at $p$, both conclusions apply.

\begin{table}[htbp]
\centering
\caption{Equality in \eqref{eq:sector} when $\alpha\beta>0$}
\label{tab:sectorcases}
\begin{tabular}{@{}lcccc@{}}
\hline
Condition & Maximizer of $g$ & Minimizer of $g$ & $\widehat g$ & $\widehat g(p)$ \\
\hline
$\alpha\geq\beta$ and $Z\geq0$ & $e$ & $b_i$ & $f_{ij}$ & $1$ \\
$\alpha\geq\beta$ and $Z\leq0$ & $d$ & $b_i$ & $f_{ji}$ & $0$ \\
$\beta\geq\alpha$ and $Z\geq0$ & $e$ & $b_j$ & $f_{ji}$ & $1$ \\
$\beta\geq\alpha$ and $Z\leq0$ & $d$ & $b_j$ & $f_{ij}$ & $0$ \\
\hline
\end{tabular}
\end{table}

In every row $0\leq\widehat g\leq1$ on $K$. Suppose $\alpha=\beta>0$ and $2|Z|=1$. By
Table~\ref{tab:sectorcases}, both $i\to j$ and $j\to i$ hold. The map
$(f_{ij},f_{ji})$ takes $K$ onto the square $[0,1]^2$, since the
four marked points $d,e,b_i,b_j$ map to its four vertices. In our
coordinates its two components are
\begin{displaymath}
 f_{ij}=\tfrac12(1-X+Y+2Z)
 \qquad\text{and}\qquad f_{ji}=\tfrac12(1+X-Y+2Z).
\end{displaymath}
At $p=(-\alpha,-\alpha,Z)$ both components equal $(1+2Z)/2$.
For $Z=-1/2$ the fibre therefore contains $d$ and $p$, and for
$Z=1/2$ it contains $e$ and $p$. In either case the fibre has positive
length, since $\alpha>0$. Lemma~\ref{lem:corner} now gives a contradiction.

The barycentric coordinates of $(X,Y,Z)$ with respect to the ordered
vertices $d,e,b_i,b_j$ are
\begin{displaymath}
 \frac{1-X-Y}{2}-Z,\quad \frac{1-X-Y}{2}+Z,\quad X,\quad Y.
\end{displaymath}
All four are positive precisely when $X>0$, $Y>0$, and $X+Y+2|Z|<1$.
Fix $F$ as in part~(\ref{part:sector-light}) and let $p=(-\alpha,-\beta,Z)\in F$.
On the ray $p+t(1,1,0)$, the first parameter for which $X\geq0$ and
$Y\geq0$ is $t=\max\{\alpha,\beta\}$. At this parameter
$X+Y=|\alpha-\beta|$, and both coordinates increase with $t$. Hence the ray
meets the interior of $[d,e,b_i,b_j]$ precisely when \eqref{eq:sector}
is strict at $p$.

To include the points of equality with $\alpha\geq\beta$, we increase
the first component of the direction. For $p\in F$ with $\alpha\geq\beta$,
write the ray in direction $v_\varepsilon$ as $(X(t),Y(t),Z)$, where
$X(t)=-\alpha+(1+\varepsilon)t$ and $Y(t)=-\beta+t$. The first
parameter at which both $X(t)$ and $Y(t)$ are nonnegative is
\begin{displaymath}
                  \eta=\max\{\alpha/(1+\varepsilon),\beta\}.
\end{displaymath}
If
$\alpha/(1+\varepsilon)\geq\beta$, then
$X(\eta)+Y(\eta)=\alpha/(1+\varepsilon)-\beta<\alpha-\beta$, since
$\alpha>0$. Hence $X(\eta)+Y(\eta)+2|Z|<1$. If
$\alpha/(1+\varepsilon)<\beta\leq\alpha$, then
$0\leq X(\eta)+Y(\eta)=(1+\varepsilon)\beta-\alpha\leq\varepsilon\beta$.
For all sufficiently small $\varepsilon>0$ the strict inequality
$X(\eta)+Y(\eta)+2|Z|<1$ holds for every point of $F$ in this case as well.
Indeed, at an exception both $\alpha-\beta$ and $1-2|Z|$ lie between
zero and $\varepsilon\beta$. If exceptions existed for a sequence
$\varepsilon\downarrow0$, their limit along a subsequence in $F$
would satisfy $\alpha=\beta$ and $2|Z|=1$, since $\beta$ is bounded
on $F$. The assumption $0\notin\pi(F)$ implies $\alpha=\beta>0$
at the limit, contrary to part~(\ref{part:sector-bound}). In either case, for
the chosen point $p$ we may take $t>\eta$
sufficiently close to $\eta$ that $X(t)>0$, $Y(t)>0$, and
$X(t)+Y(t)+2|Z|<1$. The point reached at time $t$ then belongs to
the interior of the tetrahedron and hence to $\inter K$. Interchanging $i$ and $j$ shows that $w_\varepsilon$
illuminates the points with $\beta\geq\alpha$.

Suppose now that \eqref{eq:sector} is strict on
$F_-=\left\{p\in F\middle\vert\beta\geq\alpha\right\}$.
If $F_-$ is empty, $v_\varepsilon$ already illuminates $F$.
Otherwise the continuous function $1-2|Z|-(\beta-\alpha)$ has
a positive minimum $\delta$ on $F_-$. Set $\gamma=\max_{F_-}\beta$.
On $F_-$ the same ray has $\eta=\beta$, so
$X(\eta)+Y(\eta)=\beta-\alpha+\varepsilon\beta$.
For $0<\varepsilon<\delta/(1+\gamma)$ we thus have
$X(\eta)+Y(\eta)+2|Z|<1$ throughout $F_-$. As before, a slightly
larger parameter gives a point in the interior of the tetrahedron.
Taking $\varepsilon$ small enough for both parts of $F$, we see that
$v_\varepsilon$ illuminates all of $F$.
Interchanging the two coordinates gives the assertion for $w_\varepsilon$.

For part~(\ref{part:sector-equality}), fix $C_{ij}$ and illuminate $[d,e]$ by the
two directions $\pm(e-d)$. The set of points of $K$ missed by both
directions is compact and projects away from the origin. Apply part~(\ref{part:sector-light}) to its points above each of the two sectors other
than $C_{ij}$, using two directions per sector. Let $R$ be the compact
set of points of $K$ missed by all six directions. Since $c(K)>7$,
$R$ is nonempty. Both boundary rays of $C_{ij}$ belong to the other
sectors, so $\pi(R)\subset\inter C_{ij}$. If \eqref{eq:sector}
were strict on all points of $R$ with $\alpha\geq\beta$, or on all
points of $R$ with $\beta\geq\alpha$, part~(\ref{part:sector-light}) would
give one direction illuminating all of $R$. This would give
$c(K)\leq7$. Hence equality occurs on both closed halves of $R$.
Since $\pi(R)\subset\inter C_{ij}$, both coordinates $\alpha$ and
$\beta$ are positive there. Part~(\ref{part:sector-bound}) excludes equality
when $\alpha=\beta$. By
Table~\ref{tab:sectorcases} there is at least one of the indicated
arrows. If only $i\to j$ holds, the equality point with
$\alpha>\beta$ must have $Z>0$, and the one with $\beta>\alpha$
must have $Z<0$. The first and fourth rows of Table~\ref{tab:sectorcases}
give the two uniqueness assertions.
\end{proof}

\begin{proposition}\label{prop:normalform}
Let the five points of $K$ in \eqref{eq:radon} be pairwise antipodal
with respect to $K$, with every four affinely independent. Suppose
that $K$ is not a parallelepiped and $c(K)>7$. After
relabelling the three base points in \eqref{eq:radon} and applying a
nonsingular affine transformation, we have $K\subseteq[0,1]^3$,
$d=O=(0,0,0)$ and $e=I=(1,1,1)$, with
\begin{equation}\label{eq:normalform}
 b_1=(\sigma_1,1,0),\qquad b_2=(0,\sigma_2,1)
 \qquad\text{and}\qquad b_3=(1,0,\sigma_3),
\end{equation}
where $0<\sigma_i<1$ for $1\leq i\leq3$.
The only arrows are $1\to2$, $2\to3$ and $3\to1$, with corresponding
functionals $z$, $x$ and $y$, respectively. The three cube edges
given by $x=0$ and $y=1$, by $y=0$ and $z=1$, and by $z=0$ and $x=1$
are disjoint from $K$.
\end{proposition}

\begin{proof}
We first prove that the directed graph on $\{1,2,3\}$ contains a
cycle of length three. Suppose it contains no such cycle. By
Lemma~\ref{lem:sectors}(\ref{part:sector-equality}) we can choose one arrow on each unordered
pair. In the absence of a directed three-cycle, the three chosen arrows
can be labelled $i\to j$, $j\to k$ and $i\to k$. Furthermore $k\to i$
fails, since that arrow would complete a cycle with $i\to j$ and
$j\to k$. Apply the uniqueness assertion of Lemma~\ref{lem:sectors}(\ref{part:sector-equality})
to the sole arrow $i\to k$ between $i$ and $k$. Since $f_{ij}$ has
its maximum at $e$ and its minimum at $b_i$, this uniqueness gives
$f_{ij}=f_{ik}$. Likewise $f_{jk}$ has its minimum at $d$ and its
maximum at $b_k$, so $f_{jk}=f_{ik}$. All three functionals already
have the normalization \eqref{eq:slab}. The two equalities are
incompatible with $f_{ij}(b_j)=1$ and $f_{jk}(b_j)=0$.

Label the cycle $1\to2\to3\to1$ and consider the affine map
\begin{displaymath}
           x\longmapsto\bigl(f_{23}(x),f_{31}(x),f_{12}(x)\bigr).
\end{displaymath}
This map takes $K$ into the unit cube. By \eqref{eq:slab} the images
of $d$ and $e$ are $O$ and $I$, respectively, and the images of
$b_1,b_2,b_3$ are as in \eqref{eq:normalform}, initially with
$0\leq\sigma_i\leq1$. With $O$ as origin, the determinant of the
three columns given by the images of $b_1,b_2,b_3$ is
\begin{displaymath}
 \begin{vmatrix}
 \sigma_1&0&1\\
 1&\sigma_2&0\\
 0&1&\sigma_3
 \end{vmatrix}
 =1+\sigma_1\sigma_2\sigma_3\geq1.
\end{displaymath}
Hence the affine map is nonsingular, and we use its coordinates from now on.

The difference body $K-K$ contains the three coordinate unit
vectors. For the first, project the segment $[O,b_2]$ in the face
$x=0$ and the segment $[b_3,I]$ in the face $x=1$ onto the
$yz$-plane. For each $\eta\in[0,1]$ the first projection contains
$(\sigma_2\eta,\eta)$, and the second contains
$(\sigma_2\eta,\sigma_3+(1-\sigma_3)\sigma_2\eta)$. Subtract the
second height from the first. This difference is $-\sigma_3\leq0$ at
$\eta=0$ and $(1-\sigma_3)(1-\sigma_2)\geq0$ at $\eta=1$.
Continuity gives an intersection of the two projected segments.
The point of $[b_3,I]$ over this intersection minus the point of
$[O,b_2]$ over the same intersection is $(1,0,0)$. Cyclic permutation gives the two other unit
vectors. This proof also applies when a parameter is $0$ or $1$.

If $K$ met the cube edge defined by $x=0$ and $y=1$, its projection onto the
$xy$-plane would be the entire square. Indeed, $O$, $I$ and $b_3$
project to the other three vertices of the square. Lemma~\ref{lem:square}
would then contradict the hypotheses on $K$. Cyclic
permutation excludes the other two asserted edges. Either endpoint
of any of the three edges carrying $b_1$, $b_2$ and $b_3$ lies on one
of the excluded edges. Hence $0<\sigma_i<1$ for each index.

Suppose that one reverse arrow also occurs. After a cyclic permutation
write the cycle as $i\to j\to k\to i$ and the reverse arrow as
$j\to i$. Then $f_{ji}(b_i)=1$ whereas $0<f_{jk}(b_i)<1$, and
$f_{ji}(b_j)=0$ whereas $0<f_{ki}(b_j)<1$. Thus $f_{ji}$ equals
neither $f_{jk}$ nor $f_{ki}$. If $k\to j$ failed, uniqueness for
the arrow $j\to k$ in Lemma~\ref{lem:sectors}(\ref{part:sector-equality}) would force
$f_{ji}=f_{jk}$, since $f_{ji}$ has its maximum at $e$ and its minimum
at $b_j$. Likewise, if $i\to k$ failed, uniqueness for $k\to i$
would force $f_{ji}=f_{ki}$, since $f_{ji}$ has its minimum at $d$
and its maximum at $b_i$. Thus all six arrows would hold.

Consider then the equality point in $C_{ij}$ with
$\alpha>\beta>0$ given by Lemma~\ref{lem:sectors}(\ref{part:sector-equality}). For $Z\geq0$,
the first row of Table~\ref{tab:sectorcases} forces $f_{ik}=f_{ij}$,
since $f_{ik}$ separates $e$ from $b_i$ with $e$ at its maximum.
This is impossible because $f_{ik}(b_k)=1$ and $0<f_{ij}(b_k)<1$.
For $Z\leq0$, the functional $-f_{ki}$ has its maximum at $d$ and
its minimum at $b_i$. Since $f_{ki}(d)=0$ and
$f_{ki}(e)=1$, the normalization of $-f_{ki}$ is $f_{ki}$. Hence the second row
of Table~\ref{tab:sectorcases} forces $f_{ki}=f_{ji}$. But
$0<f_{ki}(b_j)<1$ and $f_{ji}(b_j)=0$. This excludes the reverse
arrows and completes the proof.
\end{proof}
\section{Seven directions in the remaining configuration}\label{sec:finish}
Write $O=(0,0,0)$ and $I=(1,1,1)$. In directions such as $I$ and
$-I$ we identify $I$ with its position vector.

\begin{lemma}\label{lem:initial}
Let $K$ be a three-dimensional convex body. Suppose that $[O,I]\subseteq K\subseteq[0,1]^3$,
that $(O,I)\subseteq\inter K$, and that $e_1,e_2,e_3\notin K$.
There is an index $i$ and there are two directions which together
illuminate $[O,I]\cup(K\cap[O,e_i])$.
\end{lemma}
\begin{proof}
If $K\cap[O,e_i]=\{O\}$ for some $i$, use the directions $I$ and
$-I$. They illuminate $O$ and $I$, respectively, and each point of
$(O,I)$ lies in $\inter K$.

Now suppose that each intersection $K\cap[O,e_i]$ has positive
length. Write $K\cap[O,e_1]=[O,L]$ with $L=(\lambda,0,0)$.
Since $e_1\notin K$, we have $0<\lambda<1$. Choose
$\lambda<\tau<1$ and put $w=\tau I-L$. The point $L+w=\tau I$
lies in $\inter K$. Moreover, all three coordinates of $w$ are
positive. The convex hull of the three segments $K\cap[O,e_i]$ is a
tetrahedron contained in $K$, and $O+\varepsilon w$ belongs to its
interior for all sufficiently small $\varepsilon>0$. Thus $w$
illuminates both endpoints of $[O,L]$ and hence the entire segment.
The direction $-I$ illuminates every point of $[O,I]$ other than $O$.
\end{proof}

\begin{proof}[Proof of Theorem~\ref{thm:main}]
Choose five points of $K$ that are pairwise antipodal with respect to
$K$. Proposition~\ref{prop:coplanar} gives the conclusion if four of
the chosen points are coplanar. Suppose therefore that every four are
affinely independent. Assume, to the contrary, that $K$ is not a
parallelepiped and that $c(K)>7$. By Proposition~\ref{prop:normalform}
we may use the coordinates of \eqref{eq:normalform}. In particular,
the edge exclusions in the proposition give $e_1,e_2,e_3\notin K$. By a cyclic permutation of the coordinates
and of the labels $b_1,b_2,b_3$, we may take $i=1$ in
Lemma~\ref{lem:initial}. Fix the two directions supplied by that lemma.
We shall use the fact that these directions illuminate $K\cap[O,e_1]$
when seeking a common direction for the equality points in one half
of each of two adjacent sectors.
By \eqref{eq:facelocus} below, any such point with $y=0$ would lie on
$[O,e_1]$. A direction entering the cube from $y=1$ has negative
second coordinate and points outside the cube at $y=0$.

Let $\pi$ be the projection along $I$ used to define the sectors.
Recall that $\pi(O)$ is the origin in the image plane and that
$u_i=\pi(b_i)$ for $1\leq i\leq3$.

The part of $\partial K$ missed by both fixed directions is compact,
and its projection omits the origin, since the fibre there is $[O,I]$.
Lemma~\ref{lem:sectors}(\ref{part:sector-light}) gives two further directions illuminating
every point of this compact set above $C_{31}$. Denote by $F$ the
set of boundary points missed by all four directions. This set is
compact, and $\pi F$ lies in $C_{12}\cup C_{23}$ and is disjoint from
$C_{31}$.

In each of $C_{12}$ and $C_{23}$ take the closed half bounded by the
common ray $-\pos\{u_2\}$ and the ray $\alpha=\beta$ in that
sector. The latter ray has direction $-(u_i+u_j)$ in $C_{ij}$
(see Figure~\ref{fig:sectorhalves}). In $C_{12}$ the common ray has $\alpha=0$, so the selected
half is $\beta\geq\alpha$. In $C_{23}$ the common ray has $\beta=0$,
so the selected half is $\alpha\geq\beta$. For each of the two
sectors, let $E_{ij}$ consist of the points of $F$ above its selected
half at which equality holds in \eqref{eq:sector}. Each $E_{ij}$ is
compact, since the half is closed and the sector coordinates depend
continuously on the point. Put $E=E_{12}\cup E_{23}$. If one direction
illuminates $E$, the inequality is strict at each point of $F$ above
either selected half that this direction misses. Lemma~\ref{lem:sectors}(\ref{part:sector-light})
then gives one direction for the remainder above each sector.

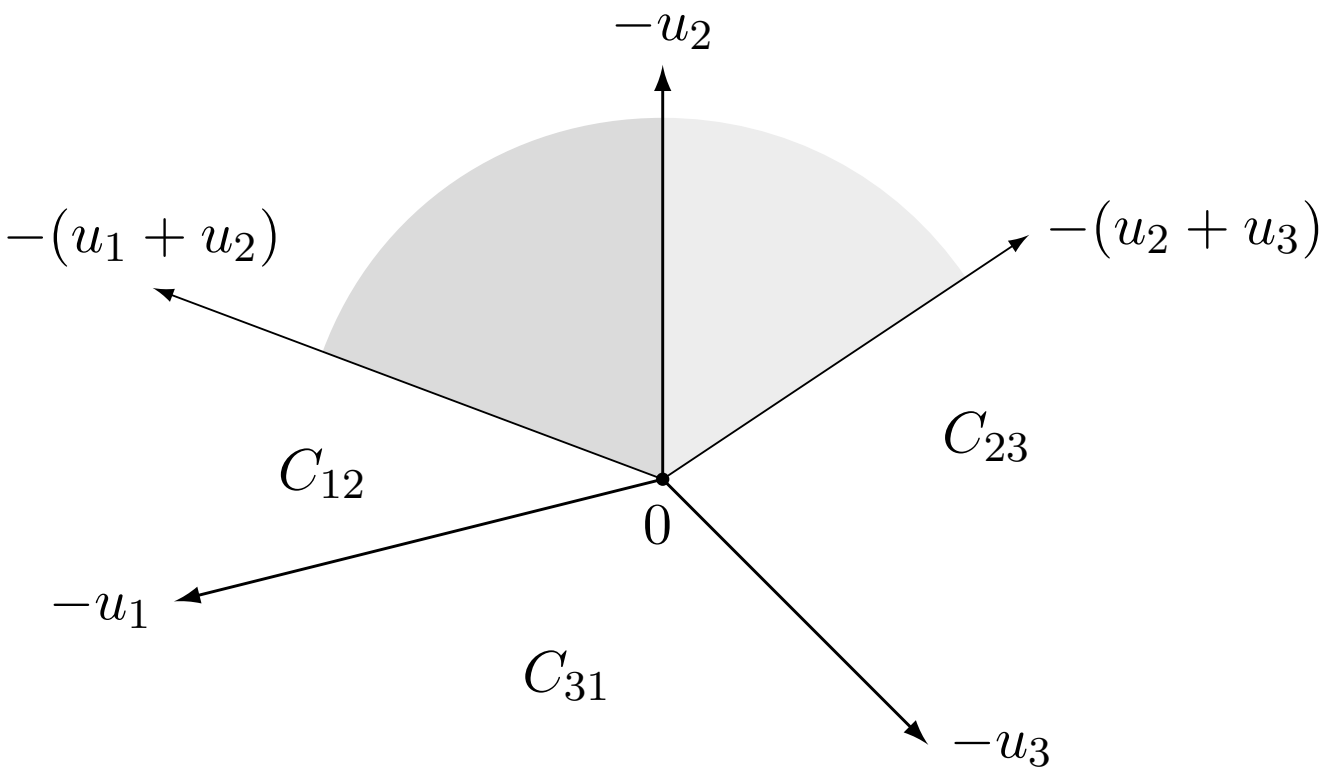
\begin{figure}[htbp]
\centering
\setlength{\unitlength}{1pt}
\begin{picture}(265,152)
  % In this projection plane the three generating ray directions are
  % (-8,-2), (0,5), and (3,-3). The inner rays follow their pairwise sums.
  \put(0,0){\color[gray]{0.86}%
   \moveto(138,59)\lineto(74,83)%
   \curveto(84,110)(109,127)(138,127)%
   \closepath\fillpath}%
  \put(0,0){\color[gray]{0.93}%
   \moveto(138,59)\lineto(138,127)%
   \curveto(161,127)(182,116)(195,97)%
   \closepath\fillpath}%
  \linethickness{0.55pt}
  \Vector(138,59)(46,36)
  \Vector(138,59)(138,137)
  \Vector(138,59)(188,9)
  \linethickness{0.35pt}
  \Vector(138,59)(42,95)
  \Vector(138,59)(207,105)
  \put(138,59){\circle*{2.5}}
  \small
  \put(42,35){\makebox(0,0)[r]{$-u_1$}}
  \put(138,140){\makebox(0,0)[b]{$-u_2$}}
  \put(192,9){\makebox(0,0)[l]{$-u_3$}}
  \put(40,99){\makebox(0,0)[b]{$-(u_1+u_2)$}}
  \put(210,106){\makebox(0,0)[l]{$-(u_2+u_3)$}}
  \put(74,60){\makebox(0,0){$C_{12}$}}
  \put(199,67){\makebox(0,0){$C_{23}$}}
  \put(120,22){\makebox(0,0){$C_{31}$}}
  \put(137,54){\makebox(0,0)[t]{$0$}}
\end{picture}
\caption{The shaded halves of $C_{12}$ and $C_{23}$ in the projection along $I$.}
\label{fig:sectorhalves}
\end{figure}

For $p=(x,y,z)$ in cube coordinates, suppose that $\pi(p)\in C_{ij}$.
Write $(-\alpha,-\beta,Z)$ for its coordinates relative to the
ordered pair $(i,j)$ in Section~\ref{sec:reduction}. Since
$\pi(p)=-\alpha\pi(b_i)-\beta\pi(b_j)$, there is a scalar $\omega$
such that $p=\omega I-\alpha b_i-\beta b_j$. In affine form this is
\begin{displaymath}
 p=(1-\omega+\alpha+\beta)O+\omega I-\alpha b_i-\beta b_j.
\end{displaymath}
The $Z$-coordinates of $O,I,b_i,b_j$ are $-1/2,1/2,0,0$, respectively.
It follows that $Z=\omega-(1+\alpha+\beta)/2$.

We claim that
\begin{equation}\label{eq:facelocus}
 E\subseteq
 \left\{(x,y,z)\in K\middle\vert z=0\text{ and }x>y\right\}
 \cup
 \left\{(x,y,z)\in K\middle\vert x=1\text{ and }y>z\right\}.
\end{equation}
Take $p\in E_{12}$ projecting into $\inter C_{12}$. Then
$\beta>\alpha>0$, since Lemma~\ref{lem:sectors}(\ref{part:sector-bound})
excludes equality when $\alpha=\beta>0$. For the indices $1,2$ only the arrow
$1\to2$ is possible. Table~\ref{tab:sectorcases} therefore gives
$f_{12}(p)=0$, that is, $z=0$. Substituting $b_1$ and $b_2$ from
\eqref{eq:normalform} into the expression for $p$ gives
$x-y=(1-\sigma_1)\alpha+\sigma_2\beta>0$.
Similarly, if $p\in E_{23}$ projects into $\inter C_{23}$, then
$\alpha>\beta>0$. Only the arrow $2\to3$ is possible, so the table
gives $f_{23}(p)=1$, that is, $x=1$. Writing
$p=\omega I-\alpha b_2-\beta b_3$ gives
$y-z=(1-\sigma_2)\alpha+\sigma_3\beta>0$.

Since $\pi F$ avoids $C_{31}$, the only remaining possibility is that
$p\in E$ projects onto the common ray of $C_{12}$ and $C_{23}$.
For some $\kappa>0$, the pair $(\alpha,\beta)$ is $(0,\kappa)$ in
$C_{12}$ and $(\kappa,0)$ in $C_{23}$. Both representations give
$p=\omega I-\kappa b_2$. Hence its cube coordinates are
$(\omega,\omega-\kappa\sigma_2,\omega-\kappa)$ and its height in
either sector is $Z=\omega-(1+\kappa)/2$.
Equality in \eqref{eq:sector} now gives
$|2\omega-1-\kappa|+\kappa=1$, whence $\omega=\kappa$ or
$\omega=1$. In the first case $z=0$ and $x-y=\kappa\sigma_2>0$.
In the second case $x=1$ and $y-z=\kappa(1-\sigma_2)>0$.
This proves \eqref{eq:facelocus}. Moreover $y>0$ at every point
of $E$. Indeed, a point in the first set in \eqref{eq:facelocus}
with $y=0$ would lie in $K\cap[O,e_1]$, which the two initial
directions illuminate. In the second set $y>z\geq0$.

The direction $v=(-1,0,1)$ increases $z$ on the face $z=0$ and
decreases $x$ on the face $x=1$. The quantities $y$ and $x+z$ are
constant on lines parallel to $v$, so we use the projection
$\pi_v(x,y,z)=(y,x+z)$. On the line $y=0$, the images of $O$ and
$b_3$ have heights $0$ and $1+\sigma_3$, respectively. On $y=1$,
the images of $b_1$ and $I$ have heights $\sigma_1$ and $2$.
Interpolating between the lower endpoints and between the upper
endpoints shows that $\pi_v[O,b_3,b_1,I]$ is the trapezoid given by
$0\leq y\leq1$ and
\begin{equation}\label{eq:trapezoid}
       \sigma_1 y\leq x+z\leq1+\sigma_3+(1-\sigma_3)y .
\end{equation}
Both inequalities in \eqref{eq:trapezoid} are strict on $E$.
When $z=0$ and $x>y$, the lower bound follows from
$x>y\geq\sigma_1y$ and the upper bound from $x\leq1<1+\sigma_3$.
When $x=1$ and $y>z$, one has $\sigma_1y<1\leq1+z$ and
$1+z<1+y\leq1+\sigma_3+(1-\sigma_3)y$.

Since $y>0$ on $E$, the only side of the trapezoid that $\pi_v(E)$
can meet is the segment $[\pi_v(b_1),\pi_v(I)]$ in Figure~\ref{fig:trapezoid}.

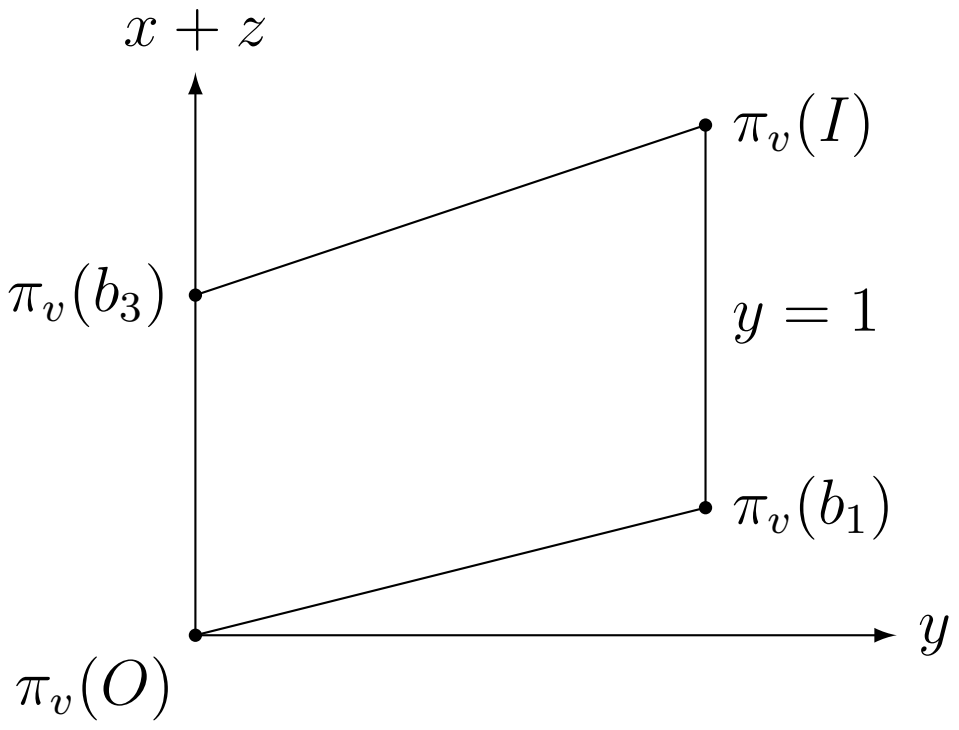
\begin{figure}[htbp]
\centering
\setlength{\unitlength}{1pt}
\begin{picture}(228,125)(0,1)
  \put(50,12){\vector(1,0){132}}
  \put(50,12){\vector(0,1){106}}
  \put(186,12){\makebox(0,0)[l]{$y$}}
  \put(50,122){\makebox(0,0)[b]{$x+z$}}
  \put(50,12){\line(4,1){96}}
  \put(50,76){\line(3,1){96}}
  \put(146,36){\line(0,1){72}}
  \put(50,12){\circle*{2.5}}
  \put(50,76){\circle*{2.5}}
  \put(146,36){\circle*{2.5}}
  \put(146,108){\circle*{2.5}}
  \put(46,8){\makebox(0,0)[tr]{$\pi_v(O)$}}
  \put(45,76){\makebox(0,0)[r]{$\pi_v(b_3)$}}
  \put(151,36){\makebox(0,0)[l]{$\pi_v(b_1)$}}
  \put(151,108){\makebox(0,0)[l]{$\pi_v(I)$}}
  \put(151,72){\makebox(0,0)[l]{$y=1$}}
\end{picture}
\caption{The trapezoid $\pi_v[O,b_3,b_1,I]$ in the $(y,x+z)$-plane.}
\label{fig:trapezoid}
\end{figure}

If $p=(x,y,z)\in E$ has $y<1$, then $0<y<1$ and
$\pi_v(p)$ lies in the interior of the trapezoid. Since the trapezoid
is contained in $\pi_v K$, the line $p+\mathbb Rv$ meets $\inter K$
by the projection identity in Section~\ref{sec:prelim}.
For $z=0$ the ray from $p$ in direction $-v$ leaves the cube through
$z=0$, and for $x=1$ it leaves through $x=1$. Thus the interior point
on the line lies on the ray in direction $v$. This proves that $v$
illuminates $p$.

The direction $v$ is parallel to the supporting plane $y=1$.
For $p\in E$ in this plane, \eqref{eq:facelocus} gives $p=(1,1,z)$
with $z<1$. Since $K$ misses the edge defined by $x=1$ and $z=0$,
we also have $z>0$. In the plane $y=1$ write
\begin{displaymath}
 p+\tau v=(1-\lambda-\mu)p+\lambda I+\mu b_1,\qquad\text{where}\quad
 \mu=\frac{\tau}{1-\sigma_1}
 \quad\text{and}\quad \lambda=\frac{\tau+z\mu}{1-z}.
\end{displaymath}
For all sufficiently small $\tau>0$ all three coefficients are positive,
so $p+\tau v\in\relint[p,I,b_1]$.

We claim that $v-\delta e_2$ illuminates every point of $E$ for all
sufficiently small $\delta>0$. Otherwise there would exist
$\delta_n\downarrow0$ and $p_n\in E$ such that $v-\delta_n e_2$
does not illuminate $p_n$. By compactness we may assume $p_n\to p\in E$.
If $y(p)<1$, choose $\tau>0$ with $p+\tau v\in\inter K$. Then
$p_n+\tau(v-\delta_n e_2)\in\inter K$ for all sufficiently large $n$.
If $y(p)=1$, choose $\tau>0$ so that $q=p+\tau v\in\relint[p,I,b_1]$.
Fix $s\in\inter K$. Since $y(s)<1$, the tetrahedron
$T=[p,I,b_1,s]$ is three-dimensional. At $q$ the three barycentric
coordinates in $T$ belonging to $p,I,b_1$ are positive. They remain
positive at $r_n=p_n+\tau(v-\delta_n e_2)$ for all sufficiently large
$n$, since $r_n\to q$. The fourth coordinate is
$(1-y(r_n))/(1-y(s))$, because the other three vertices have second
coordinate one. It is positive since $y(r_n)\leq1-\tau\delta_n$.
Thus $r_n\in\inter T\subseteq\inter K$, again a contradiction.

Fix $\delta>0$ so small that $v-\delta e_2$ illuminates $E$.
Let $F'$ consist of the points of $F$ unilluminated by $v-\delta e_2$.
The set $F'$ is compact and disjoint from both $E_{12}$ and $E_{23}$.
Thus Lemma~\ref{lem:sectors}(\ref{part:sector-light}) gives one direction
for the points of $F'$ above $C_{12}$ and one for those above $C_{23}$.
Together with the two initial directions, the two used above $C_{31}$,
and $v-\delta e_2$, these give $c(K)\leq7$, a contradiction.
\end{proof}
\section{One five-point set in two convex bodies}\label{sec:examples}
We now fix five vertices of the unit cube and vary the convex body
containing them. Write $O=(0,0,0)$ and $I=(1,1,1)$, and put
\begin{displaymath}
 S=\{O,e_1,e_2,e_3,I\}
 \qquad\text{and}\qquad P=\conv S.
\end{displaymath}
In the Radon partition of $S$, the segment $[O,I]$ meets the triangle
$[e_1,e_2,e_3]$ at its centroid.

\begin{proposition}\label{prop:six}
Let $K$ be a three-dimensional convex body containing
$S=\{O,e_1,e_2,e_3,e_1+e_2+e_3\}$. If the points of $S$ are
pairwise antipodal with respect to $K$ and $a(K)=5$, then
$5\leq c(K)\leq6$.
\end{proposition}
\begin{proof}
For $i\in\{1,2,3\}$, choose a linear functional $f_i$ with minimum
zero on $K$ at $O$ and maximum one on $K$ at $e_i$. Since
$f_i(I)=\sum_{j=1}^3f_i(e_j)\leq1$, the nonnegative terms
$f_i(e_j)$ with $j\ne i$ must both be zero. Hence $f_i(x)=x_i$ and
$P\subseteq K\subseteq[0,1]^3$. Put $M=\{e_1+e_2,e_2+e_3,e_3+e_1\}$.
If a vertex $v\in M$ belonged to $K$, each point of $S$ would be
antipodal to $v$ in $K$ by a pair of coordinate planes. This would
give six pairwise antipodal points. Thus $M\cap K=\varnothing$.
Write $\operatorname{dist}_\infty(M,K)$ for the distance between
these two sets in the maximum norm. By compactness we may choose
\begin{displaymath}
 0<\varepsilon<\min\{1,\operatorname{dist}_\infty(M,K)\}.
\end{displaymath}

Within $[0,1]^3$, the polytope $P$ is determined by the three
inequalities $x_i+x_j-x_k\leq1$, one for each $k$, where
$\{i,j,k\}=\{1,2,3\}$. The five points of $S$ satisfy these
inequalities. Conversely, let $x$ be a point of the cube satisfying
all three. If $x_1+x_2+x_3\leq1$, then $x\in[O,e_1,e_2,e_3]$.
Otherwise put $\lambda=(x_1+x_2+x_3-1)/2$. Each inequality gives
$x_k-\lambda\geq0$, and $x$ is the convex combination of
$I,e_1,e_2,e_3$ with coefficients $\lambda,x_1-\lambda,x_2-\lambda,
x_3-\lambda$, respectively.

Choose $I$ as a direction at $O$. For each $i$ let $u_i$ have $i$th
coordinate $-1$ and both other coordinates $\varepsilon$. In addition
to $I,u_1,u_2,u_3$, take the directions
\begin{displaymath}
 w_1=(-\varepsilon,-\varepsilon,-1)
 \qquad\text{and}\qquad w_2=(-1,-1,-\varepsilon).
\end{displaymath}
For a full-dimensional polytope given as the intersection of finitely
many supporting halfspaces, a direction
illuminates a boundary point if and only if it moves the point strictly
into each of the halfspaces whose boundary contains it. Indeed, all
inequalities already strict at the point remain strict for a sufficiently
small positive step. The direction $I$ illuminates $O$ in $P$. At $e_i$ the direction
$u_i$ points strictly into the cube and decreases the left-hand sides
of the two inequalities for $P$ that are equalities at $e_i$.
At $I$ the direction $w_2$ points strictly into the cube and decreases
the left-hand sides of all three inequalities for $P$, since
$0<\varepsilon<1$. Thus each vertex of $P$ admits a direction in
this family taking it into $\inter P$. By convexity these directions
illuminate all points of $P$ with respect to $K$.

Let $x\in K\setminus P$. For each $v=e_i+e_j\in M$ let $k$ be the
remaining index. Since $x$ lies in the unit cube,
\begin{displaymath}
 \|x-v\|_1=(1-x_i)+(1-x_j)+x_k=2-(x_i+x_j-x_k).
\end{displaymath}
Thus the inequality $x_i+x_j-x_k\leq1$ defining $P$ in the cube is
equivalent to $\|x-v\|_1\geq1$. Choose $v=e_i+e_j$ with
$\|x-v\|_1<1$ and put $y_l=|x_l-v_l|$ for $1\leq l\leq3$.
To cross the plane $x_i+x_j-x_k=1$ into $P$, we increase
$\sum_l y_l$ through one while keeping all three entries positive
at the crossing. Choose $m$ with $y_m=\|x-v\|_\infty$.
The choice of $\varepsilon$ gives $y_m>\varepsilon$, so we shall
allow only this entry to decrease.

If $m=i$, use $u_j$, and if $m=j$, use $u_i$. In the coordinates
$(1-x_i,1-x_j,x_k)$, the selected vector decreases $y_m$ at
rate $\varepsilon$ and increases the other two entries at rates one
and $\varepsilon$. If $m=k$, choose $w_1$ when $k\in\{1,2\}$ and
$w_2$ when $k=3$. The selected vector then decreases $y_k$ at rate
$\varepsilon$ and increases the other two entries at rates $1$
and $\varepsilon$ when $k\in\{1,2\}$, and at rates $1$ and $1$ when
$k=3$. Write $u$ for the direction selected and $x(t)=x+tu$ for $t\geq0$.
The sum $(1-x_i(t))+(1-x_j(t))+x_k(t)$ equals
$\sum_l y_l+\gamma t$ for some $\gamma\geq1$. It reaches one at
$\tau=(1-\sum_l y_l)/\gamma$. Since
$0<y_m\leq\sum_l y_l<1$, we have $0<\tau<1$.
At $t=\tau$ the decreasing entry is $y_m-\varepsilon\tau>0$,
and both increasing entries are positive as well.
The three entries sum to one, so each is less than one. Hence
$x(\tau)$ lies in the interior of the cube and
$x_i(\tau)+x_j(\tau)-x_k(\tau)=1$.

The other two inequalities for $P$ are strict at $x(\tau)$. Indeed,
adding the left-hand side of either of them to
$x_i(\tau)+x_j(\tau)-x_k(\tau)$ gives twice one coordinate of
$x(\tau)$, which is strictly less than two. For $t>\tau$ sufficiently
close to $\tau$, the selected inequality becomes strict and all
other inequalities remain strict. Hence $x(t)\in\inter P\subseteq\inter K$.
This gives $c(K)\leq6$, and
$a(K)\leq c(K)$ gives the lower bound.
\end{proof}

For $0<\eta<1/4$ let $K_\eta$ be the intersection of $[0,1]^3$
with the three halfspaces
\begin{equation}\label{eq:cut}
      (1-x_i)+(1-x_j)+3x_k\geq\eta,
      \qquad \{i,j,k\}=\{1,2,3\}.
\end{equation}

\begin{example}\label{ex:fixedfive}
For every $0<\eta<1/4$, the set $S$ is a maximum antipodal set of
both $P$ and $K_\eta$. Moreover, $c(P)=5$ and $c(K_\eta)=6$.
\end{example}
\begin{proof}
For $P=\conv S$, every pair of vertices lies on opposite coordinate
supporting planes. Choosing one illuminating direction for each vertex
gives $a(P)=c(P)=5$.

For each $k$ the cutting plane in \eqref{eq:cut} removes a tetrahedron at
$v=e_i+e_j$. Its three new vertices lie on the three cube edges
issuing from $v$. The removed tetrahedron lies in the closed
$\ell_1$-ball of radius $\eta$ about $v$. The three such balls are
pairwise disjoint. Thus $K_\eta$ has the five vertices of $S$ and
nine new vertices, each on an edge joining a removed vertex to a
retained vertex. For each $s\in S$ form the group consisting of $s$
and every new vertex on a cube edge with endpoint $s$. Each new vertex
belongs to exactly one group. The coordinate supporting planes show that
the five retained vertices are pairwise antipodal with respect to $K_\eta$.

We verify that no two vertices in the same group are antipodal with
respect to $K_\eta$. The group of $O$ contains only $O$. For the group
of $e_i$, use the direction with $i$th coordinate $-1$ and both other
coordinates one. It illuminates $e_i$. Each new vertex in this group
lies on the edge $[e_i,e_i+e_j]$ for some $j\ne i$. At this vertex
the direction points into the open halfspaces $x_i<1$ and $x_k>0$,
where $k$ is the remaining index. It increases the left-hand side of the active
cut inequality \eqref{eq:cut} at rate three. Hence this one direction
illuminates the whole group.

The group of $I$ consists of $I$ and the three points
$q_k=e_i+e_j+(\eta/3)e_k$ on the edges $[e_i+e_j,I]$. Every direction
$(-\mu_1,-\mu_2,-\mu_3)$ with all $\mu_l>0$ illuminates $I$.
At $q_k$ it points into the open halfspaces $x_i<1$ and $x_j<1$,
and the left-hand side of the cut inequality active at $q_k$ changes
at rate $\mu_i+\mu_j-3\mu_k$. Thus the direction illuminates $q_k$
precisely when
\begin{equation}\label{eq:threecuts}
                  \mu_i+\mu_j>3\mu_k .
\end{equation}
For any two distinct indices $k$ and $l$, set $\mu_k=\mu_l=1/4$
and set the remaining coefficient equal to one. Inequality
\eqref{eq:threecuts} then holds at $q_k$ and $q_l$. Thus each pair
in the group of $I$ has a common illuminating direction.
Any direction illuminating $q_1,q_2,q_3$ simultaneously must have
three negative coordinates, since at $q_k$ the two coordinates other
than the $k$th are one. For such a direction
$(-\mu_1,-\mu_2,-\mu_3)$, summing \eqref{eq:threecuts} over $k$ would
give $2\sum_l\mu_l>3\sum_l\mu_l$ with $\mu_l>0$ for every $l$.
Hence no single direction illuminates all three points.

By the pairwise illumination proved above, an antipodal set of
vertices contains at most one member of each of the five groups. The same cardinality bound holds
for antipodal sets of arbitrary points of $K_\eta$. To see this, fix for
each pair in such a set a pair of opposite supporting faces containing
the respective points. For each point intersect all the chosen faces
assigned to it and choose a vertex of their intersection. This
intersection is a nonempty face and its vertex is a vertex of $K_\eta$.
The replacements for each pair remain on the original opposite
supporting faces, so they are distinct and antipodal. This proves
$a(K_\eta)=5$, and Proposition~\ref{prop:six} gives $c(K_\eta)\leq6$.

Suppose that five directions illuminate $K_\eta$. No direction can
illuminate two of the five points of $S$, so these directions may be
assigned bijectively to the points they illuminate in $S$. At a
point of $S$ each coordinate plane through the point forces the
corresponding component of its direction to be positive at coordinate
zero and negative at coordinate one. At $q_k$ the $i$th and $j$th
coordinates are one. Among the five assigned directions only the
one illuminating $I$ has both the $i$th and $j$th components negative.
Thus the direction assigned to $I$ would have to illuminate all
three of $q_1,q_2,q_3$, which we have shown to be impossible. Hence
$c(K_\eta)=6$.
\end{proof}

By affine invariance, Proposition~\ref{prop:six} gives $c(K)\leq6$
whenever a maximum antipodal set of $K$ is affinely equivalent to $S$.
Our results leave open whether $c(K)=7$ can occur when $a(K)=5$
and whether it can occur when $a(K)=6$.

\end{document}